\documentclass[11pt,twoside]{article} 
\usepackage{bbm}
\usepackage{amsmath,amssymb}
\makeatletter
\newcommand*{\mint}[1]{%
  \mint@l{#1}{}%
}
\newcommand*{\mint@l}[2]{%
  \@ifnextchar\limits{%
    \mint@l{#1}%
  }{%
    \@ifnextchar\nolimits{%
      \mint@l{#1}%
    }{%
      \@ifnextchar\displaylimits{%
        \mint@l{#1}%
      }{%
        \mint@s{#2}{#1}%
      }%
    }%
  }%
}
\newcommand*{\mint@s}[2]{%
  \@ifnextchar_{%
    \mint@sub{#1}{#2}%
  }{%
    \@ifnextchar^{%
      \mint@sup{#1}{#2}%
    }{%
      \mint@{#1}{#2}{}{}%
    }%
  }%
}
\def\mint@sub#1#2_#3{%
  \@ifnextchar^{%
    \mint@sub@sup{#1}{#2}{#3}%
  }{%
    \mint@{#1}{#2}{#3}{}%
  }%
}
\def\mint@sup#1#2^#3{%
  \@ifnextchar_{%
    \mint@sup@sub{#1}{#2}{#3}%
  }{%
    \mint@{#1}{#2}{}{#3}%
  }%
}
\def\mint@sub@sup#1#2#3^#4{%
  \mint@{#1}{#2}{#3}{#4}%
}
\def\mint@sup@sub#1#2#3_#4{%
  \mint@{#1}{#2}{#4}{#3}%
}
\newcommand*{\mint@}[4]{%
  \mathop{}%
  \mkern-\thinmuskip
  \mathchoice{%
    \mint@@{#1}{#2}{#3}{#4}%
        \displaystyle\textstyle\scriptstyle
  }{%
    \mint@@{#1}{#2}{#3}{#4}%
        \textstyle\scriptstyle\scriptstyle
  }{%
    \mint@@{#1}{#2}{#3}{#4}%
        \scriptstyle\scriptscriptstyle\scriptscriptstyle
  }{%
    \mint@@{#1}{#2}{#3}{#4}%
        \scriptscriptstyle\scriptscriptstyle\scriptscriptstyle
  }%
  \mkern-\thinmuskip
  \int#1%
  \ifx\\#3\\\else_{#3}\fi
  \ifx\\#4\\\else^{#4}\fi
}
\newcommand*{\mint@@}[7]{%
  \begingroup
    \sbox0{$#5\int\m@th$}%
    \sbox2{$#5\int_{}\m@th$}%
    \dimen2=\wd0 %
    \let\mint@limits=#1\relax
    \ifx\mint@limits\relax
      \sbox4{$#5\int_{\kern1sp}^{\kern1sp}\m@th$}%
      \ifdim\wd4>\wd2 %
        \let\mint@limits=\nolimits
      \else
        \let\mint@limits=\limits
      \fi
    \fi
    \ifx\mint@limits\displaylimits
      \ifx#5\displaystyle
        \let\mint@limits=\limits
      \fi
    \fi
    \ifx\mint@limits\limits
      \sbox0{$#7#3\m@th$}%
      \sbox2{$#7#4\m@th$}%
      \ifdim\wd0>\dimen2 %
        \dimen2=\wd0 %
      \fi
      \ifdim\wd2>\dimen2 %
        \dimen2=\wd2 %
      \fi
    \fi
    \rlap{%
      $#5%
        \vcenter{%
          \hbox to\dimen2{%
            \hss
            $#6{#2}\m@th$%
            \hss
          }%
        }%
      $%
    }%
  \endgroup
}
\usepackage{mathrsfs}
\usepackage{amssymb}
\usepackage{amsmath}
\usepackage{amsthm}
\usepackage{amsfonts}
\usepackage{color}
\usepackage{graphicx}
\usepackage[active]{srcltx}
\usepackage{tikz}
\usepackage{pgflibraryarrows}
\usepackage{pgflibrarysnakes}

\usepackage[cp1252]{inputenc}

\usepackage{mathrsfs}
\usepackage{graphicx}

\usepackage[active]{srcltx}

\allowdisplaybreaks

\usepackage{comment}
\usepackage{titletoc}
\titlecontents{section}[0pt]{\addvspace{2pt}\filright}
              {\contentspush{\thecontentslabel\ }}
              {}{\titlerule*[8pt]{.}\contentspage}

\def\rr{{\mathbb R}}

\def\bint{{\ifinner\rlap{\bf\kern.35em--}
\int\else\rlap{\bf\kern.45em--}\int\fi}\ignorespaces}

\def\bbint{{\ifinner\rlap{\bf\kern.35em--}
\hspace{0.078cm}\int\else\rlap{\bf\kern.45em--}\int\fi}\ignorespaces}

\def\dfrac{\displaystyle\frac}

\newtheorem{thm}{Theorem}[section]
\newtheorem{lem}[thm]{Lemma}
\newtheorem{prop}[thm]{Proposition}
\newtheorem{rem}[thm]{Remark}
\numberwithin{equation}{section}
\usepackage[numbers,square]{natbib}

\title
{\Large\bf   $C^{1,\alpha}$-Regularity of the Planar Orthotropic p-Laplacian Equation 
}
\author{Miao Qianyun, Xiao Xinyan}
\begin{document}

\arraycolsep=1pt
\allowdisplaybreaks
 \maketitle

\begin{center}
\begin{minipage}{13.5cm}\small
 \noindent{\bf Abstract.}\quad
We establish local $C^{1,\alpha}$ estimates for weak solutions of the planar
orthotropic $p$-Laplace equation, for every $1<p<\infty$.
The H\"older exponent and the constant in the estimate depend only on $p$,
and the gradient seminorm is controlled by the oscillation of the solution.
For $p>2$, the proof relies on gradient estimates in intrinsic rectangles,
compactness of normalized solutions, and an improvement of flatness.
The singular range follows by planar duality.
 \end{minipage}
\end{center}
\tableofcontents
\section{Introduction}
Let $\Omega\subset\rr^2$ be an open set and let $1<p<\infty$.
We are concerned with the local regularity of weak solutions to the
orthotropic $p$-Laplace equation
\begin{align}\label{aeq}
    -\sum_{i=1}^2\bigl(|u_{x_i}|^{p-2}u_{x_i}\bigr)_{x_i}=0\qquad \text{ in }\Omega.
\end{align}
A function $u\in W^{1,p}_{\mathrm{loc}}(\Omega)$ is a local weak solution
of \eqref{aeq} if
\begin{align}\label{weak equation}
    \int_\Omega \sum_{i=1}^2 |u_{x_i}|^{p-2}u_{x_i}\varphi_{x_i}\,\mathrm{d}x=0
    \qquad\text{for every }\varphi\in C_0^\infty(\Omega).
\end{align}
By convexity, this is equivalent to local minimality of the functional
\begin{align}\label{functional}
    \frak{F}(w,\Omega')=\frac{1}{p}\int_{\Omega'}\bigl(|w_{x_1}|^p+|w_{x_2}|^p\bigr)\,\mathrm{d}x,
\end{align}
namely, $\frak{F}(u,\Omega')\le\frak{F}(u+\varphi,\Omega')$ for every
open set $\Omega'\Subset\Omega$ and every
$\varphi\in W^{1,p}_0(\Omega')$.

The main difficulty is the degeneracy in the coordinate directions.
Indeed, for $p>2$, the Hessian of the integrand in \eqref{functional} is
$$
    D^2_\xi\left(\frac{|\xi_1|^p+|\xi_2|^p}{p}\right)
    =(p-1)\begin{pmatrix}|\xi_1|^{p-2}&0\\0&|\xi_2|^{p-2}\end{pmatrix},
    \qquad \xi\in\rr^2.
$$
Thus ellipticity can be lost even where $Du\ne0$.
For $1<p<2$, the coefficients are singular when a gradient component vanishes.
The equation therefore does not have the usual $p$-Laplacian structure.
For the classical $p$-Laplace equation in the plane, optimal qualitative
regularity was established by \cite{im1989}.

Local Lipschitz estimates for orthotropic problems with $p\ge2$ were proved
by \cite{bbj2016} in the plane, and by
\cite{bblv2018} in arbitrary dimensions.
\cite{bb18} established local $C^1$ regularity in the
plane for every $1<p<\infty$.
Explicit logarithmic moduli of continuity for the gradient were obtained
by \cite{lr2018} for $p\ge2$, and by
\cite{r2019} for $1<p<2$.
For $C^1$ regularity under more general planar degeneracy assumptions,
we refer to \cite{ll2024}.

For $p>2$, the optimal gradient exponent $1/(p-1)$ was conjectured
in \cite[Remark~1.1]{bb18}.
The purpose of the present paper is to obtain a local $C^{1,\alpha}$ estimate
by intrinsic rescaling and an improvement of flatness.
Our argument yields an exponent $\alpha=\alpha(p)>0$.
The result can be stated as follows.
\begin{thm}\label{thm: main}
    Let $u$ be a local weak solution of \eqref{aeq}. There exist $C=C(p)>0$ and $\alpha=\alpha(p)\in(0,1)$ such that 
    \begin{align}\label{thm: inequality C1alpha}
        [Du]_{C^{0,\alpha}(B_{R/2}(z))}\le \frac{C}{R^{1+\alpha}}\operatorname{osc}_{B_R(z)}u,\qquad B_R(z)\Subset \Omega.
    \end{align}
     In particular, $u\in C^{1,\alpha}_{\rm{loc}}(\Omega)$.
\end{thm}

The proof for $p>2$ starts from the known $C^1$ regularity and follows
an improvement of flatness scheme inspired by \cite{es2008}.
We begin by deriving gradient estimates for normalized solutions in
rectangles whose width depends on the affine slope and the flatness.
Compactness then gives a limit equation with local $C^1$ regularity.
This yields an improvement of the affine approximation on a smaller
rectangle. Iteration gives the H\"older estimate.
The case $p=2$ follows from the interior estimates for harmonic functions,
whereas $1<p<2$ is reduced to the exponent $p/(p-1)>2$ by planar duality.

Section~2 collects preliminary estimates. Sections~3 and~4 establish
the gradient bounds and compactness, respectively. The improvement of
flatness and its iteration are given in Section~5. Section~6 completes
the proof of Theorem~\ref{thm: main}.

\section{Preliminaries}
\subsection{Notations and Known Regularity Results}
We always assume
\begin{align}\label{defQ}
    Q=\{(x_1,x_2)\in\rr^2:\,\,|x_1|\le1,\,|x_2|\le 1\}.
\end{align}
Consider a weak solution $u$ of the equation \eqref{aeq} in a region containing the thin rectangle
$$
Q_h=\{(x_1,x_2)\in\rr^2:|x_1|\le h,\ |x_2|\le1\},
$$
where
\begin{align}\label{intrinsic h}
h=\begin{cases}
\max\{|a|^{(p-2)/2},\lambda^{(p-2)/p}\},&p>2,\\
1,&p=2,\\
\min\{|a|^{(p-2)/2},\lambda^{(p-2)/p}\},&1<p<2,
\end{cases}
\end{align}
 and $0<\lambda<1$ is small.
We normalize by assumptions
\begin{align}\label{condition:u0=0}
    u(0)=0.
\end{align}
We assume next the flatness condition that our solution $u$ is very close in the sup-norm to the linear $l=\mathbf{e}\cdot x$:
\begin{align}\label{condition:flatness condition}
    \max_{Q_h}|u-\mathbf{e}\cdot x|\le \lambda,
\end{align}
 Denote the 2-dimensional unit vector 
\begin{align}
    \mathbf{e}:=(a,b),
\end{align}
with conditions $a^2+b^2=1$ and $|b|\ge \frac{1}{\sqrt{2}}$.

In fact, the condition \eqref{condition:flatness condition} implies that the interior gradient bounds
$$
\sup_{\frac12Q_h}|u_{x_1}-a|\le C\frac{\lambda}{h},
\qquad
\sup_{\frac12Q_h}|u_{x_2}-b|\le C\lambda,
$$
for some $C=C(p)>0$, here 
$$
\frac12Q_h=\{(x_1,x_2)\in\rr^2:|x_1|\le h/2,\ |x_2|\le1/2\}.$$
This will be shown in Proposition \ref{prop}.\\
Next, we recall some previous estimates in \cite{bb18} and \cite{lr2018}.
By the Main Theorem and Theorems~2.4 and~2.12 of \cite{bb18},
every local weak solution of \eqref{aeq} is in $C^1_{\mathrm{loc}}(\Omega)$.
Testing the weak formulation \eqref{weak equation} with $\varphi=\eta^p u$, where
$0\le\eta\in C_c^\infty(B_1)$, gives
$$
\begin{aligned}
\sum_{i=1}^2\int\eta^p|u_{x_i}|^p
&=-p\sum_{i=1}^2\int\eta^{p-1}u|u_{x_i}|^{p-2}u_{x_i}\eta_{x_i}\\
&\le\frac12\sum_{i=1}^2\int\eta^p|u_{x_i}|^p
+C\int|u|^p|D\eta|^p,
\end{aligned}
$$
for $C=C(p)$, where the last inequality makes use of Young's inequality. Absorbing and using the estimates in \cite[Inequality 2-11 and 2-32]{bb18} on smaller balls yields
$$
\|Du\|_{L^\infty(B_{1/2})}\le C\|u\|_{L^\infty(B_1)},
$$
for some positive constant $C=C(p)$.
In particular, if $\|u\|_{L^\infty(B_1)}\le M$, then
$$
\|Du\|_{L^\infty(B_{3/4})}
+\sum_{i=1}^2\bigl\||u_{x_i}|^{(p-2)/2}u_{x_i}\bigr\|_{W^{1,2}(B_{3/4})}
\le C, 
$$
where the constant $C=C(p,M)$ is positive.
These estimates give a uniform function
\begin{align}\label{omega 1}
|Du(x)-Du(y)|\le\omega_{p,M}(|x-y|),\qquad x,y\in B_{1/2},
\end{align}
where 
\[
\omega_{p,M}(t)=
\begin{cases}
0,&t=0,\\[2mm]
\displaystyle
\frac{C(p)M}{[\log(e/t)]^{1/\max\{p,2\}}},
&0<t\le1,
\end{cases}
\]
for which is non-decreasing and tends to zero as $t\to0$.

\subsection{The Maximum and Minimum Principles}
In this subsection, we will focus on the following equation 
 \begin{align}\label{AB equation}
        \partial_{x_1}A(v_{x_1})+\partial_{x_2}B(v_{x_2})=0.
    \end{align}
where $A,B:\mathbb{R}\to\mathbb{R}$ are continuous and strictly increasing.
We begin with maximum and minimum principles for $C^1$ solutions
and their first derivatives.
\begin{lem}\label{lem: AB}
    Let $v\in C^1$ solve \eqref{AB equation}
    near a closed square. Let $A,B$ be continuous and strictly increasing, For every interior square $S$, 
    \begin{align*}
        \min_{\partial S}v_{x_i}\le v_{x_i}\le \max_{\partial S}v_{x_i}\qquad \text{ in }S,\quad i=1,2.
    \end{align*}
    The boundary maximum and minimum principle also holds for $v$ itself.
    The same holds for $\Psi(v_{x_i})$, if $\Psi$ is increasing and continuous.
\end{lem}
\begin{proof}
    Let $v$ and $\widetilde{v}$ be two $C^1$ solutions of \eqref{AB equation}. Suppose $v\le \widetilde{v}$ on $\partial S$. Test their difference with $\varphi=(v-\widetilde{v})_+\in W^{1,2}_0(S)$:
    \begin{align*}
        0=\int_{\{v>\widetilde{v}\}}[A(v_{x_1})-A(\widetilde{v}_{x_1})](v_{x_1}-\widetilde{v}_{x_1})\,\mathrm{d}x+\int_{\{v>\widetilde{v}\}}[B(v_{x_2})-B(\widetilde{v}_{x_2})](v_{x_2}-\widetilde{v}_{x_2})\,\mathrm{d}x.
    \end{align*}
 The strict monotonicity gives $\bigl|D(v-\widetilde{v})_+\bigl|=0$ a.e. in $\{v>\widetilde{v}\}$, then
    \begin{align*}
        D(v-\widetilde{v})_+=0\quad \text{ a.e. in }S
    \end{align*}
     and Poincar\'e inequality gives
     \begin{align*}
         \|(v-\widetilde{v})_+\|_{L^2(S)}\le C\|D(v-\widetilde{v})_+\|_{L^2(S)}=0,
     \end{align*}
     which means $v\le \widetilde{v}$ in $S$.
     Fix $d>0$. Put
     \begin{align*}
         K_+=\max_{\partial S}v_{x_i}+d,\quad K_-=\min_{\partial S}v_{x_i}-d.
     \end{align*}
     For all small $t>0$, let $\mathbf{e}_i$ be the coordinate unit vector,
     \begin{align*}
         tK_-\le v(x+t\mathbf{e}_i)-v(x)=t\int_0^1v_{x_i}(x+st\mathbf{e}_i)\,\mathrm{d}s\le tK_+, \qquad x\in \partial S.
     \end{align*}
     Apply comparison to the translated solutions:
     \begin{align*}
         v(x)+tK_-\le v(x+t\mathbf{e}_i)\le v(x)+tK_+\qquad x\in S.
     \end{align*}
     Hence
     \begin{align*}
     K_-\le\frac{v(x+t\mathbf{e}_i)-v(x)}{t}\le K_+
     \end{align*}
     and let $t\downarrow0$
     \begin{align*}
         K_-\le v_{x_i}(x)\le K_+.
     \end{align*}
     Let $d\downarrow0$. Apply $\Psi$ to the resulting inequalities.
\end{proof}
We next derive an interior $L^\infty$ estimate for continuous
$W^{1,2}$ functions satisfying the boundary maximum and minimum
principles. 
\begin{lem}\label{lem: f}
    Let $0<s<\tau$ and $f\in W^{1,2}(\tau Q)\cap C(\tau Q)$. Assume 
    \begin{align*}
        \min_{\partial(rQ)}f\le f\le \max_{\partial (rQ)}f \quad \text{ in }rQ, \qquad s<r<\tau.
    \end{align*}
    Then 
    \begin{align}\label{eq:trace}
        \|f\|_{L^\infty(sQ)}\le C\Big(\|f\|_{L^2(\tau Q)}+\|Df\|_{L^2(\tau Q)}\Big),
    \end{align} 
    for some $C=C(s,\tau)$.
\end{lem}
\begin{proof}
By Fubini's theorem, we have
    \begin{align*}
        \int_s^\tau\int_{\partial(rQ)}(f^2+|Df|^2)\,\mathrm{d}\mathcal{H}^1\,\mathrm{d}r\le \int_{\tau Q} (f^2+|Df|^2)\,\mathrm{d}x.
    \end{align*}
    Choose an admissible trace radius $r\in(s,\tau)$ such that 
    \begin{align*}
        \int_{\partial(rQ)}(f^2+|Df|^2)\,\mathrm{d}\mathcal{H}^1\le \frac{1}{\tau-s}\int_{\tau Q}(f^2+|Df|^2)\,\mathrm{d}x.
    \end{align*}
    Since $|\mathcal{H}^1(\partial (rQ))|=8r$, choose $z\in\partial(rQ)$ with $|f(z)|^2\le\frac{1}{8r}\int_{\partial(rQ)}f^2\,\mathrm{d}\mathcal{H}^1$, then 
    \begin{align*}
        \sup_{sQ}|f|^2&\le \max_{\partial(rQ)}|f|^2\\
        &\le |f(z)|^2+2\int_{\partial(rQ)}|f||Df|\,\mathrm{d}\mathcal{H}^1\\
        &\le \frac{1}{8r}\int_{\partial(rQ)}f^2\,\mathrm{d}\mathcal{H}^1+2\Big(\int_{\partial(rQ)}f^2\,\mathrm{d}\mathcal{H}^1\Big)^{1/2}\Big(\int_{\partial(rQ)}|Df|^2\,\mathrm{d}\mathcal{H}^1\Big)^{1/2}\\
        &\le C\int_{\tau Q}(f^2+|Df|^2)\,\mathrm{d}x,
    \end{align*}
    for some $C=C(s,\tau)$.
\end{proof}
\section{Lipschitz Regularity }
In this section, let $u$ be the weak solution to
\begin{align}\label{equation 3}
    -\sum_{i=1}^2(|u_{x_i}|^{p-2}u_{x_i})_{x_i}=0 \quad \text{ in }Q_h,
\end{align}
whose corresponding weak formulation is 
\begin{align}\label{weak 3}
-\sum_{i=1}^2\int_{Q_h}|u_{x_i}|^{p-2}u_{x_i}\varphi_{x_i}\,\mathrm{d}x=0\quad \text{ for }\varphi\in C_0^\infty(Q_h),
\end{align}
with $h$ defined by \eqref{intrinsic h}.
For $|a|\le2$, $1/2\le|b|\le2$, and $0<\lambda<1$, assume $u$ satisfies the flatness condition
\begin{align}\label{repeat flatness condition}
\max_{Q_h}|u-ax_1-bx_2|\le\lambda.
\end{align}
Let $(x_1,x_2)=(hy_1,y_2)$ and 
\begin{align}\label{w}
w(y_1,y_2)=\frac{u(hy_1,y_2)-ahy_1-by_2}{\lambda}.
\end{align}
Then $\|w\|_{L^\infty(Q)}\le1$, and
\begin{align}\label{chain rule}
u_{x_1}(hy_1,y_2)=a+\frac{\lambda}{h}w_1,\qquad
u_{x_2}(hy_1,y_2)=b+\lambda w_2.
\end{align}
Here the notations $w_1,w_2$ denote derivatives in the current coordinates.
Define the function 
$g_p(t)=|t|^{p-2}t$ for $t\in \rr$.
Taking $\varphi(x)=\psi(x_1/h,x_2)$ with $\psi\in C_c^\infty(Q)$ in \eqref{weak equation}, we have
\begin{align}
    \int_Qg_p(u_{x_1})\psi_1+hg_p(u_{x_2})\psi_2\,\mathrm{d}x=0.
\end{align}
Subtracting the constant fluxes and dividing the weak equation by $h\lambda$ gives
$$
\int_Q\left[
\frac{g_p(a+\lambda w_1/h)-g_p(a)}{h\lambda}\psi_1
+\frac{g_p(b+\lambda w_2)-g_p(b)}{\lambda}\psi_2\right]\,\mathrm{d}y=0.
$$
For simplicity, we denote
\begin{align}\label{A}
A(s)=\frac{g_p(a+\lambda s/h)-g_p(a)}{h\lambda},
\end{align}
and
\begin{align}\label{B}
B(t)=\frac{g_p(b+\lambda t)-g_p(b)}{\lambda}.
\end{align}
The corresponding weak formulation is
\begin{align}\label{weak AB}
\int_Q[A(w_1)\varphi_1+B(w_2)\varphi_2]\,\mathrm{d}y=0,
\qquad\varphi\in C_c^\infty(Q).
\end{align}
Those facts ensure that, for given small enough  $0<\lambda<1$, there exists a constant
$C_0= C_0(p)$ such that if $u$ fulfills \eqref{repeat flatness condition} with $|a|\le 2$ and $1/2\le |b|\le 2$, then the weak solution $w$ to \eqref{weak AB} satisfies uniformly Lipschitz regularity.
\begin{prop}\label{prop}
   Let $p>2$ and assume the weak solution $u$ to equation \eqref{weak 3} satisfies the flatness condition \eqref{repeat flatness condition} for $|a|\le 2$ and $1/2\le |b|\le 2$. 
    The rescaled function $w$ is defined by \eqref{w}, with $0<\lambda<1$. For some  $1>\overline{\lambda}\ge \lambda>0$, then there exists $C_0\ge 1$ depend only on $p$ such that
    \begin{align}\label{prop:C0 1/2Q}
        \|Dw\|_{L^\infty(\frac{1}{2}Q)}\le C_0.
    \end{align}
\end{prop}
In order to establish local
Lipschitz estimates for weak solutions $w$ to \eqref{weak AB}, we need to prove the following Lemmas.
 \subsection{Energy Estimates to Weak Solution $w$}
In the beginning,
recalling the definition of $A$,
by the homogeneity of $g_p$, one can observe that 
\begin{align}\label{eq:normalizedA}
A(s)&=\frac{g_p(a+\lambda s/h)-g_p(a)}{h\lambda}\notag\\
&=\frac{g_p(ah^{2/(2-p)}+\lambda h^{p/(2-p)}s)-g_p(ah^{2/(2-p)})}{\lambda h^{p/(2-p)}}\notag\\
&=(p-1)\int_0^s|ah^{2/(2-p)}+\lambda h^{p/(2-p)}\tau|^{p-2}\,\mathrm{d}\tau.
\end{align}
As the definition of $h$, we have
\begin{align}\label{set:cd}
|ah^{2/(2-p)}|\le 1,\quad 0<\lambda h^{p/(2-p)}\le 1,\quad
\max\{|ah^{2/(2-p)}|,\lambda h^{p/(2-p)}\}=1.
\end{align}
To simplify the notation, denote $c=ah^{2/(2-p)}$ and $d=\lambda h^{p/(2-p)}$.
 
 Now, with this in hand, we discuss some energy estimates for the weak solution $w$ to \eqref{weak AB}, in additional assumption 
$$0<m\le B'(\theta w_2(x))\le L,$$
for some $\theta\in[0,1]$.

\begin{lem}\label{lem:step1}
Fix $0<m\le L$.
Assume that 
\begin{align}\label{condition:B}
m\le B'\bigl(\theta w_2(x)\bigr)\le L,
\end{align}
for every $x\in RQ$ and $\theta\in[0,1]$. Then for $0<r<\rho_1<R$
\begin{align}
    \int_{\rho_1 Q}(|Dw|^2+d^{p-2}|w_1|^p)\,\mathrm{d}x\le C,
\end{align}
where $C=C(p,r,R,m,L)$ is some positive constant.
\end{lem}
\begin{proof}
Since $c\in[-1,1]$, $d\in[0,1]$ and $\max\{|c|,d\}=1$, we have
 $\max\{|c|^{p-2},d^{p-2}\}=1$.
 We first claim, for $s\in\rr$
\begin{align}
A(s)s\ge C^{-1}(|c|^{p-2} s^2+d^{p-2}|s|^p)\quad\text{ and }\quad
|A(s)|\le C(|c|^{p-2}|s|+d^{p-2}|s|^{p-1}),\label{eq:Aenergy}
\end{align}
for some $C=C(p)$.
By the definition of $A$, we observe that
$$
A(s)s=(p-1)s^2\int_0^1|c+d\theta s|^{p-2}\,\mathrm{d}\theta.
$$
In order to prove \eqref{eq:Aenergy}, it suffices to show that
\begin{align}\label{twoside}
C^{-1}(|c|^{p-2}+d^{p-2}|s|^{p-2})\le\int_0^1|c+d\theta s|^{p-2}\,\mathrm{d}\theta\le C(|c|^{p-2}+d^{p-2}|s|^{p-2}).
\end{align}
Indeed,on the one hand, the upper bound in \eqref{twoside} can be directly obtained by the fundamental inequality 
\[
(a+b)^\gamma\le 2^{\max\{\gamma-1,0\}}(a^\gamma+b^\gamma),
\qquad a,b\ge0,\quad \gamma>0.
\]
On the other hand, if $|ds|\le 2|c|$ for $0\le \theta\le 1/4$, we have $|c+d\theta s|\ge (1-2\theta)|c|\ge \frac{1}{2}|c|$, which can immediately get 
\begin{align*}
    \int_0^1|c+d\theta s|^{p-2}\,\mathrm{d}\theta\ge \int_0^{1/4}\left(\frac{|c|}{2}\right)^{p-2}\,\mathrm{d}\theta=\frac{1}{2^p}|c|^{p-2}.
\end{align*}
Otherwise, if $|ds|>2|c|$ for $3/4\le \theta \le 1$, we have $|c+d\theta s|\ge (2\theta-1)|ds|\ge \frac{1}{4}|ds|$, which implies that 
\begin{align*}
    \int_0^1|c+d\theta s|^{p-2}\,\mathrm{d}\theta\ge \int_{3/4}^1\left(\frac{|ds|}{4}\right)^{p-2}\,\mathrm{d}\theta=\frac{1}{4^{p-1}}|ds|^{p-2}.
\end{align*}
This completes the proof of \eqref{twoside} and then get the desired claim \eqref{eq:Aenergy}.
Moreover, thanks to \eqref{condition:B}, we have 
\begin{align}
B(t)t=t^2\int_0^1B'(\theta t)\,\mathrm{d}\theta\ge mt^2\quad \text{ and }\quad|B(t)|=\left|t\int_0^1B'(\theta t)\,\mathrm{d}\theta\right|\le L|t|,\label{eq:Benergy}
\end{align}
 where $t\in [0,w_2(x)]$ for every $x\in RQ$.

For $0<r<\rho_1<R$, let
$\eta\in C_c^\infty(RQ)$ satisfy $0\le\eta\le1$, $\eta=1$ on
$\rho_1Q$, and $|D\eta|\le C$, where the constant $C=C(r,R)>0$.
Test $\varphi=\eta^p w$ in the weak equation \eqref{weak AB}:
$$
\int\eta^p[A(w_1)w_1+B(w_2)w_2]\,\mathrm{d}x
=-p\int\eta^{p-1}w[A(w_1)\eta_1+B(w_2)\eta_2]\,\mathrm{d}x.
$$
For every $\sigma>0$, using \eqref{eq:Aenergy}, \eqref{eq:Benergy}, $\|w\|_{L^\infty(Q)}\le 1$ and Young's inequality, we can deduce that
$$
\begin{aligned}
&\qquad\left|p\int\eta^{p-1}w[A(w_1)\eta_1+B(w_2)\eta_2]\,\mathrm{d}x\right|\\
&\le C 
|c|^{p-2}\eta^{p-1}|w_1||D\eta|+Cd^{p-2} \eta^{p-1}|w_1|^{p-1}|D\eta|+ L\eta^{p-1}|w_2||D\eta|\\
&\le C\sigma|c|^{p-2} w_1^2
+C|c|^{p-2} |D\eta|^2+C\sigma d^{p-2}|w_1|^p
+C d^{p-2} |D\eta|^p+C\sigma L^2 w_2^2
+C|D\eta|^2,
\end{aligned}
$$
where $C=C(p,\sigma,L)$.
Choose $\sigma>0$ so small that $C\sigma \le 1/2$ and $C\sigma L^2\le m/2 $, owing to $p>2$, $|c|\le 1$ and $d\le 1$,  we get that
\begin{align*}
    \int_{\rho_1Q}(|c|^{p-2}w_1^2+d^{p-2}|w_1|^p+m^2w_2^2)\,\mathrm{d}x\le C|c|^{p-2}+Cd^{p-2}+C\le C
\end{align*}
where $C=C(p,r,R,m,L)$ is a positive constant.
If $|c|=1$, we immediately get
$\int_{\rho_1Q} w_1^2 \,\mathrm{d}x\le C$. If $d=1$, it is easy to get $\int_{\rho_1Q}|w_1|^p\,\mathrm{d}x\le C$. Using H\"older's
inequality, we can deduce that
\begin{align}\label{bound:w1}
\int_{\rho_1Q}w_1^2\,\mathrm{d}x
\le |\rho_1Q|^{1-2/p}\left(\int_{\rho_1Q}|w_1|^p\,\mathrm{d}x\right)^{2/p}\le C.
\end{align}
Consequently, we get the estimate
\begin{align}
\int_{\rho_1Q}(|Dw|^2+d^{p-2}|w_1|^p)\,\mathrm{d}x&=\int_{\rho_1Q}w_1^2\,\mathrm{d}x+\int_{\rho_1Q}(d^{p-2}|w_1|^p+w^2_2)\,\mathrm{d}x\nonumber\\
&\le \int_{\rho_1Q}w_1^2\,\mathrm{d}x+\max\{1,m^{-1}\}\int_{\rho_1Q}(d^{p-2}|w_1|^p+mw^2_2)\,\mathrm{d}x\nonumber\\
&\le \int_{\rho_1Q}w^2_1\,\mathrm{d}x+\max\{1,m^{-1}\}\int_{\rho_1Q}(|c|^{p-2}w_1^2+d^{p-2}|w_1|^p+mw_2^2)\,\mathrm{d}x\nonumber\\
&\le C,
\label{eq:energy}
\end{align}
where $ C=C(p,r,R,m,L).$
\end{proof}
Let $e_1$ be the first coordinate vector and set 
\begin{align}\label{e1}
\delta_\ell f(y)=\frac{[f(y+\ell e_1)-f(y)]}{\ell}.
\end{align}
For $\varphi\in C_c^\infty(\rho_1Q)$ and $\ell\ne0$ sufficiently small, subtraction of \eqref{weak AB} gives
$$
\int\delta_\ell A(w_1)\varphi_1+
\delta_\ell B(w_2)\varphi_2=0.
$$
We expand the differences $\delta_\ell A(w_1)$ and $\delta_\ell B(w_2)$ of the above equation:
$$
\begin{aligned}
\delta_\ell A(w_1)
&=\left(\int_0^1A'(w_1(y)+\theta[w_1(y+\ell e_1)-w_1(y)])\,\mathrm{d}\theta\right)
\delta_\ell w_1=:a_\ell\delta_\ell w_1,\\
\delta_\ell B(w_2)
&=\left(\int_0^1B'(w_2(y)+\theta[w_2(y+\ell e_1)-w_2(y)])\,\mathrm{d}\theta\right)
\delta_\ell w_2=:b_\ell\delta_\ell w_2.
\end{aligned}
$$
\begin{lem}\label{lem:step2}
    Let $0<m\le L$, assume $B$ satisfying \eqref{condition:B}, then for $0<r<\rho_2<\rho_1$
    \begin{align}
    \int_{\rho_2Q} (a_\ell|\delta_\ell w_1|^2+|\delta_\ell w_2|^2)\,\mathrm{d}x\le C,
    \end{align}  
    for some constant $C=C(p,r,R,L)>0$.
\end{lem}
\begin{proof}

 By the definition of $A$ and $B$, we have
\begin{align}\label{ABbound}
0\le a_\ell\le C\bigl(|c|^{p-2}+
d^{p-2}|w_1(y)|^{p-2}+d^{p-2}|w_1(y+\ell e_1)|^{p-2}\bigr)
\qquad\text{ and } \quad m\le b_\ell\le L.
\end{align}
Choose a cut-off function $\eta$ to be supported strictly inside $\rho_1Q$ and $\eta\equiv 1$ on $\rho_2Q$, with $|D\eta|\le C$ for some $C=C(r,R)$. 
Choose $|\ell|$  small enough so that   $|\ell|\le\rm{dist}\{\rm{supp} \eta,\partial(\rho_1Q)\}$, since $w\in C^1$ locally, the test function $\varphi=\eta^2\delta_\ell w$ is admissible. Thus
\begin{align}\label{ineq:delta int}
\int\eta^2(a_\ell|\delta_\ell w_1|^2+b_\ell|\delta_\ell w_2|^2)
&=-2\int\eta\delta_\ell w
(a_\ell\delta_\ell w_1\eta_1+b_\ell\delta_\ell w_2\eta_2)\nonumber\\
&\le\frac12\int\eta^2(a_\ell|\delta_\ell w_1|^2+b_\ell|\delta_\ell w_2|^2)
+2\int|\delta_\ell w|^2(a_\ell\eta_1^2+b_\ell\eta_2^2),
\end{align}
here the elementary inequality $2xy\le x^2/2+2y^2$ is applied separately to both terms.
Absorption the first term of the right-hand of \eqref{ineq:delta int}, we obtain 
\begin{align}\label{absorb}
\int a_\ell|\delta_\ell w_1|^2+b_\ell|\delta_\ell w_2|^2\,\mathrm{d}x\le C\int |\delta_\ell w|^2(a_\ell\eta_1^2+b_\ell \eta_2^2).
\end{align}

Now we consider the term 
\begin{align}\label{bound al}
\int |\delta_\ell w|^2a_\ell\eta^2_1\,\mathrm{d}x&\le C\int |\delta_\ell w|^2\bigl(|c|^{p-2}+d^{p-2}|w_1(y)|^{p-2}+d^{p-2}|w_1(y+\ell e_1)|^{p-2}\bigr)\eta^2_1\,\mathrm{d}x\nonumber\\
&:=I_1+I_2+I_3.
\end{align}
The Jensen's inequality gives 
\begin{align}\label{jensen}
\int_{\operatorname{supp}\eta}|\delta_\ell w|^2\,\mathrm{d}x
\le\int_{\rho_1Q}|w_1|^2\,\mathrm{d}x\quad \text{ and }\quad \int_{\operatorname{supp}\eta}|\delta_\ell w|^q\,\mathrm{d}x
\le\int_{\rho_1Q}|w_1|^q\,\mathrm{d}x.
\end{align}
Then, we get immediately $I_1\le \int_{\rho_1Q}|w_1|^2\,\mathrm{d}x\le C.$
For the estimate of $I_2$, using H\"older's inequality and \eqref{jensen}, we have
\begin{align}\label{ineq: al second}
d^{p-2}\int_{\operatorname{supp}\eta}|\delta_\ell w|^2|w_1|^{p-2}\,\mathrm{d}x
&\le d^{p-2}\|\delta_\ell w\|_{L^p(\operatorname{supp}\eta)}^2
\|w_1\|_{L^p(\rho_1Q)}^{p-2}\nonumber\\
&\le d^{p-2}\int_{\rho_1Q}|w_1|^p\le C.
\end{align}
The estimate of translated term $I_3$ is similar to $I_2$, with its domain translated
inside $\rho_1Q$.

Moreover, by \eqref{ABbound} and \eqref{jensen}, we obtain 
\begin{align}\label{ineq:bl bound}
    \int |\delta_\ell w|^2b_\ell \eta_2^2\,\mathrm{d}x\le L\int|\delta _\ell w|^2|D\eta|^2\,\mathrm{d}x\le CL\int_{\rho_1 Q}|w_1|^2\,\mathrm{d}x\le C
\end{align}
where the last inequality makes use of \eqref{bound:w1}. 
Combining \eqref{absorb}-\eqref{ineq:bl bound} implies
\begin{align}
\int_{\rho_2Q}
\bigl(a_\ell|\delta_\ell w_1|^2+|\delta_\ell w_2|^2\bigr)\,\mathrm{d}x&\le C\int|\delta_\ell w|^2(a_\ell \eta_1^2+b_\ell \eta^2_2)\le C .
\label{eq:diff}
\end{align}
 here $C=C(p,r,R,L)$ is a positive constant.
\end{proof}
Next, we only need to show that, for small enough $0<\lambda<1$, if $u$ fulfills \eqref{repeat flatness condition} with $|a|\le 2$ and $1/2\le |b|\le 2$, the conclusions of Lemma \ref{lem:step1} and \ref{lem:step2} hold without the additional condition  on $B$.
\begin{lem}\label{lem: B condition}
Assume that the weak solution $u$ to equation \eqref{weak 3} satisfies \eqref{repeat flatness condition} for constants $|a|\le 2$ and $1/2\le |b|\le 2$.  The rescaled function $w$ is defined by \eqref{w}, with $0<\lambda<1$.
 If there exists a constant $1>\overline{\lambda}>\lambda>0$, then there exists
    \begin{align}\label{eq:Bbounds}
        0<m\le B'(\theta w_2(y))\le L
    \end{align}
   for every $y\in \frac78 Q$ and $\theta\in[0,1]$, where $m=m(p)$ and $L=L(p)$ are positive constants.
\end{lem}    
\begin{proof}
    For every $y=(y_1,y_2)\in\frac78Q$, let $x=(hy_1,y_2)$ and 
$r=\frac1{32}\min\{h,1\}$. Then $B_r(x)\subset Q_h$.
Define
$$
U(\xi)=\frac{u(x+r\xi)-u(x)}r,\qquad\text{ for } \xi=(\xi_1,\xi_2)\in B_1,
$$
which solves the equation \eqref{weak 3} in $B_1$ as well.
 Moreover, by  \eqref{repeat flatness condition}, we get 
\begin{align}\label{2lambda/r}
\|U-a\xi_1-b\xi_2\|_{L^\infty(B_1)}\le\frac{2\lambda}r.
\end{align}
Particularly, since $|a|\le 2$, $1/2\le |b|\le 2$ and $\lambda\le 1$, hence 
\begin{align}\label{Ule M}
    \|U\|_{L^\infty(B_1)}&\le \|U-a\xi_1-b\xi_2\|_{L^\infty(B_1)}+\|a\xi_1+b\xi_2\|_{L^\infty(B_1)}\nonumber\\
    &\le \frac{2\lambda}{r}+C\le C\lambda^{\min\{1,2/p\}}+C\le M
\end{align}
for some  constant $M=M(p)>0$.
For $0<t<1/4$, \eqref{omega 1}, \eqref{2lambda/r} and \eqref{Ule M} give
$$
\begin{aligned}
|\lambda w_2(y)|=|U_2(0)-b|
&\le\left|U_2(0)-\int_0^1U_2(st e_2)\,\mathrm{d}s\right|
+\left|\frac{U(te_2)-U(0)}t-b\right|\\
&\le\omega_{p,M}(t)+\frac{2\lambda}{rt}\le \omega_{p,M}(t)+C\frac{\lambda^{\min\{1,2/p\}}}{t}.
\end{aligned}
$$
First choose $t=t(p)>0$ so that $\omega_{p,M}(t)\le1/8$.
Then choose $\overline{\lambda}=\overline{\lambda}(p)>0$ so that
$C\overline{\lambda}^{\min\{1,2/p\}}/t\le1/8$.
For every $\lambda\le\overline{\lambda}$ and $y\in\frac78Q$, we obtain
\begin{align}
|\lambda w_2(y)|\le1/4,
\end{align}
which implies that $1/4 \le|b+\theta\lambda w_2(y)|\le 9/4,$ for $ 0\le\theta\le1$ and $1/2 \le|b|\le 2$.
 Therefore, we conclude
\begin{align}
0<m\le B'(\theta w_2(y))=(p-1)|b+\lambda \theta w_2(y)|^{p-2}\le L,
\end{align}
as desired, where $m=(p-1)(1/4)^{p-2}$ and $L=(p-1)(9/4)^{p-2}$ for $y\in \frac78 Q$ and $\theta\in[0,1]$.
\end{proof}
\subsection{Proof of Proposition \ref{prop}}
We are now ready to prove  the key Proposition \ref{prop}.
\begin{proof}[Proof of Proposition \ref{prop}]
First, we define
$$
\Phi(s)=\int_0^s\min\{1,|c+d\tau|^{(p-2)/2}\}\,\mathrm{d}\tau.
$$
With the simple computations, we have $|\Phi(s)|\le|s|$, $0\le\Phi'\le1$.
Moreover, Cauchy--Schwarz inequality gives
$$
\begin{aligned}
|\Phi(s)-\Phi(t)|^2
&\le |s-t|^2\int_0^1|c+d(t+\theta(s-t))|^{p-2}\,\mathrm{d}\theta\\
&=\frac{|s-t|^2}{p-1}\int_0^1A'(t+\theta(s-t))\,\mathrm{d}\theta.
\end{aligned}
$$
According to Lemma \ref{lem:step2}, recall the definition of $a_\ell$, we get 
\begin{align}\label{delta Phi}
   \int_{\rho_2Q}|\delta_\ell \Phi(w_1)|^2\,\mathrm{d}x&=\frac{1}{\ell^2}\int_{\rho_2 Q}|\Phi(w_1(y))-\Phi(w_1(y+\ell e_1)|^2\,\mathrm{d}x\nonumber\\
    &\le \int_{\rho_2Q}\frac{|\delta_\ell w_1|^2}{p-1}\int_0^1A'(w_1(y+\ell e_1)+\theta(w_1(y)-w_1(y+\ell e_1)))\,\mathrm{d}\theta\,\mathrm{d}x\nonumber\\
    &=\int_{\rho_2Q}\frac{|\delta_\ell w_1|^2}{p-1}a_\ell\,\mathrm{d}x\le C,
\end{align}
 and 
 \begin{align}\label{delta w2}
     \int_{\rho_2Q}|\delta_l w_2|^2\,\mathrm{d}x\le C.
 \end{align}
Therefore, passing to $l\to 0$, \eqref{delta Phi} and \eqref{delta w2} imply 
$$
\|\partial_1\Phi(w_1)\|_{L^2(\rho_2Q)}
+\|\partial_1w_2\|_{L^2(\rho_2Q)}\le C.
$$
Moreover, in distributions,
$
\partial_2w_1
=\partial_1w_2\in L^2(\rho_2Q).
$
We only need to focus on $\partial_2 \Phi(w_1)$, observe
$$
\begin{aligned}
\partial_2\Phi(w_1)
=\Phi'(w_1)\partial_2w_1=\min\{1,|c+dw_1|^{(p-2)/2}\}\,\partial_2w_1
\qquad\text{a.e. in }\rho_2Q.
\end{aligned}
$$
Consequently, we get
$
|\partial_2\Phi(w_1)|\le|\partial_2w_1|
=|\partial_1w_2|
$ a.e. in $\rho_2 Q$.
Together with \eqref{bound:w1}, this proves
$\|\Phi(w_1)\|_{L^{2}(\rho_2Q)}\le \|w_1\|_{L^2(\rho_2Q)}\le C$, which implies $\Phi(w_1)\in W^{1,2}(\rho_2Q)$.
 Thanks to Lemmas~\ref{lem: AB} and~\ref{lem: f}, we conclude
$$
\|\Phi(w_1)\|_{L^\infty(\rho_3Q)}\le C,
$$
for some $0<r<\rho_3<\rho_2$.

In order to obtain 
\begin{align}\label{bound:Lindty w1}
\|w_1\|_{L^\infty(\rho_3Q)}\le C.
\end{align}
we only need to show that
\begin{align}
|s|\le 2+C|\Phi(s)|,\label{eq:inversePhi}
\end{align}
for some $C=C(p)$.
 Indeed, recall the definition of $\Phi$, for the case $d=1$, we have
$$
|\Phi(s)|
\ge |s|-|\{\tau:|c+\tau|<1\}|
=|s|-2;$$
If $|c|=1$ with $cs\ge0$, it is obvious that $|\Phi(s)|=|s|$; otherwise, for 
$|c|=1$ and $cs<0$,
\begin{align*}
|\Phi(s)|&=\int_0^{|s|}\min\{1,|1-dt|^{(q-2)/2}\}\,\mathrm{d}t\\
&\ge
\begin{cases}
\displaystyle\int_0^{|s|/4}2^{-(p-2)/2}\,\mathrm{d}t
=\dfrac{2^{-(p-2)/2}}4|s|,
&d|s|\le2,\\[2mm]
\displaystyle 2^{-(p-2)/2}
\left[|s|-\left |\frac1{2d},\frac3{2d}\right|\right]
\ge\dfrac{2^{-(p-2)/2}}2|s|,
&d|s|>2.
\end{cases}
\end{align*}
Thus we obtain
$
|s|\le2+4\cdot2^{(p-2)/2}|\Phi(s)|,
$ 
which implies \eqref{eq:inversePhi} as desired. Therefore,
\begin{align}
\|w_1\|_{L^\infty(\rho_3Q)}\le C,\label{eq:w1bound}
\end{align}
for some  $C=C(r,R,p)>0$.

To prove 
\begin{align}\label{w2infty}
    \|w_2\|_{L^\infty(rQ)}\le C,
\end{align}
choose $\eta\in C_c^\infty(\rho_3Q)$ satisfying 
$$0\le\eta\le1,\quad \eta=1\text{ in }\rho_4Q\quad \text{ and }\quad
 |D\eta|\le C,$$
where $r<\rho_4<\rho_3$ and some positive constant $C=C(r,R)$. Replace $\delta_\ell f(y)$ to $(f(y+\ell e_2)-f(y))/\ell$ in \eqref{e1}
 for $
0<|\ell|<\operatorname{dist}
(\operatorname{supp}\eta,\partial(\rho_3Q)).
$
Similarly, we follow the argument in the proof of Lemma~\ref{lem:step2}
and the preceding computations step by step.
We yield \eqref{w2infty} analogous to \eqref{eq:w1bound},
for some  $C=C(r,R,p)>0$.
By setting $R=7/8$ and $r=1/2$, this completes the proof.
\end{proof}

\section{Compactness and the Limit Equation}
In this section, we establish compactness of the normalized solutions and identify the limit equation.
We shall show that the limit function belongs to $C^1_{\mathrm{loc}}(Q/2)$.
\subsection{Strong Convergence}
Let $\{\lambda_k\}_{k=1}^\infty$ with $0<\lambda_k<1$ be a sequence such that $\lambda_k\to 0$.
For every $k$, let $u^k$ be a local weak solution of 
$$-\sum_{i=1}^2(|u^k_{x_i}|^{p-2}u^k_{x_i})_{x_i}=0,\quad \text{ in } Q_{h_k},$$
 which satisfies the flatness condition
\begin{align}\label{Qhk lambdak}
\max_{Q_{h_k}}|u^k-a_kx_1-b_kx_2|\le\lambda_k,
\end{align}
where $|a_k|\le2$, $1/2\le|b_k|\le2$ and 
$
h_k=\max\{|a_k|^{(p-2)/2},\lambda_k^{(p-2)/p}\}.
$
Define rescaled  functions sequence by
\begin{align}\label{wk}
w^k(y)=\frac{u^k(h_ky_1,y_2)-a_kh_ky_1-b_ky_2}{\lambda_k},
\qquad\text{ for } y\in Q.
\end{align}
On the one hand, by Proposition~\ref{prop}, for all sufficiently large $k$, we obtain $
\|w^k\|_{L^\infty(Q)}\le1$ and there exists a constant $C_0=C_0(p)\ge 1$ such that$\|Dw^k\|_{L^\infty(Q/2)}\le C_0$.
By the Arzel\`a--Ascoli theorem and weak compactness, there exists
$w\in W^{1,\infty}(Q/2)$ such that, along a subsequence,
\begin{align}\label{strong conver and weak L2 conver}
w^k\to w\ \text{locally uniformly in }Q/2,\qquad
Dw^k\rightharpoonup Dw\ \text{in }L^2_{\mathrm{loc}}(Q/2).
\end{align}
On the other hand, the sequence $\{w^k\}$ are the weak solutions to the corresponding equations
\begin{align}\label{eq:AKBK WK}
\partial_1A^k(w^k_1)+\partial_2B^k(w^k_2)=0,
\end{align}
where we notice
$$
\begin{aligned}
A^k(s):=(p-1)\int_0^s|a_kh_k^{2/(2-p)}+\lambda_kh_k^{p/(2-p)}t|^{p-2}\,\mathrm{d}t\quad \text{ and }\quad
B^k(t):=\frac{g_p(b_k+\lambda_k t)-g_p(b_k)}{\lambda_k}.
\end{aligned}
$$
Here, recall the definition of $h_k$, we have
$$
|a_kh_k^{2/(2-p)}|\le1,\qquad 0<\lambda_kh_k^{p/(2-p)}\le1,\qquad
\max\{|a_kh_k^{2/(2-p)}|,\lambda_kh_k^{p/(2-p)}\}=1.
$$
Passing to a subsequence, we have $b_k\to b$, and the limits
$\lim_{j\to\infty}a_jh_j^{2/(2-p)}$ and $
\lim_{j\to\infty}\lambda_jh_j^{p/(2-p)}$
exist.  We denote the limits
$$c:=\lim_{j\to\infty}a_jh_j^{2/(2-p)}\quad\text{ and }\quad d:=\lim_{j\to\infty}\lambda_jh_j^{p/(2-p)} $$
Moreover, define the limit functions
$$
\begin{aligned}
A(s)=(p-1)\int_0^s\left|c+dt\right|^{p-2}\,\mathrm{d}t\quad \text{ and }\quad
B(t)=(p-1)|b|^{p-2}t,
\end{aligned}
$$
where the preceding bounds imply, $1/2\le|b|\le 2$, $$|c|\le1,\quad 0\le d\le1\quad\text{ and }\quad\max\left\{\left|c\right|,d\right\}=1.$$
For simplicity, we denote $\mathcal A^k(s,t)=(A^k(s),B^k(t))$,
$\mathcal A(s,t)=(A(s),B(t))$.

In order to prove
the strong convergence of $w^k$,
here we first establish the following Lemma.
\begin{lem}\label{L4 and L2}
    There exists some positive constant $C=C(p,C_0)$ such that 
    \begin{align}
        \label{L4 L2}
\bigl[\mathcal A^k(Dw^k)-\mathcal A^k(Dw)\bigr]\cdot(Dw^k-Dw)
\ge C^{-1}\bigl(|w^k_1-w_1|^p+|w^k_2-w_2|^2\bigr)
    \end{align}
    almost everywhere in $Q/2$. 
\end{lem}
\begin{proof}

Since Proposition \ref{prop} and \eqref{strong conver and weak L2 conver}, we have
$$\|Dw\|_{L^\infty(Q/2)}\le C_0\quad \text{ and }\quad \|Dw^k\|_{L^\infty(Q/2)}\le C_0.$$
    By the definition of $\mathcal A^k$, estimate \eqref{L4 L2}
therefore follows if we prove that
\begin{align}\label{AK,LP;BK,L2}
|A^k(s)-A^k(t)|(s-t)\ge C^{-1}|s-t|^p\quad \text{ and }\quad |B^k(s)-B^k(t)|(s-t)\ge C^{-1}|s-t|^2,
\end{align}
for any $s,t\in [-C_0,C_0]$.

Now, we begin to prove the first estimate. We divided the proof into two cases.

 If $\lambda_kh_k^{p/(2-p)}\ge[2(C_0+1)]^{-1}$, given any $s,t\in [-C_0,C_0]$, we have
$$
[A^k(s)-A^k(t)](s-t)
\ge2^{2-p}\bigl(\lambda_kh_k^{p/(2-p)}\bigr)^{p-2}|s-t|^p
\ge C^{-1}|s-t|^p,
$$
where the positive constant $C$ depends on $p$ and $C_0$. Here we use the elementary inequality 
$$|g_p(a)-g_p(b)|(a-b)\ge2^{2-p}|a-b|^p\quad \text{ for }a,b\in \rr.$$

Otherwise, 
if $\lambda_kh_k^{p/(2-p)}<[2(C_0+1)]^{-1}<1$, then it is easy to get that $|a_kh_k^{2/(2-p)}|=1$ and
$|a_kh_k^{2/(2-p)}+\lambda_kh_k^{p/(2-p)}z|\ge1/2$ for $|z|\le C_0$.
With some direct computation, by the definition of $\mathcal{A}^k$, we obtain
$$
\begin{aligned}
\bigl[A^k(s)-A^k(t)\bigr](s-t)
&=(p-1)|s-t|^2\int_0^1|a_kh_k^{2/(2-p)}+\lambda_kh_k^{p/(2-p)}(t+\theta(s-t))|^{p-2}\,\mathrm{d}\theta\\
&\ge(p-1)2^{2-p}|s-t|^2
\ge C^{-1}|s-t|^p.
\end{aligned}
$$
Next we discuss the second estimate in \eqref{AK,LP;BK,L2}.
Obviously, by choosing some integer $k$ large enough such that $\lambda_kC_0\le1/4$, 
one infers that
$$
[B^k(s)-B^k(t)](s-t)
\ge(p-1)4^{2-p}|s-t|^2.
$$
\end{proof}
Now we are ready to prove that there exists a subsequence $\{w^k\}$, still indexed by $k$, such that $w^k\to w$ locally uniformly in $Q/2$, where $w\in W^{1,\infty}(Q/2)$ is  a function. 
\begin{lem}[Strong convergence of $w^k$]\label{lem:strong-convergence}
Let $w^k$ be defined as above. Then there exists a function
$w\in W^{1,\infty}(Q/2)$ such that $w^k\to w$ locally uniformly in $Q/2$ and
\begin{align}\label{eq:strong-gradient-convergence}
w^k_1\to w_1\quad\text{in }L^p_{\mathrm{loc}}(Q/2),\qquad
w^k_2\to w_2\quad\text{in }L^2_{\mathrm{loc}}(Q/2).
\end{align}
\end{lem}
\begin{proof}

In order to get \eqref{eq:strong-gradient-convergence}, combine with Lemma \ref{L4 and L2}, we only need to prove that for any compact set $K\Subset Q/2$,
$$
\begin{aligned}
\int_K\bigl(|w^k_1-w_1|^p+|w^k_2-w_2|^2\bigr)\,\mathrm{d}y
&\le C\int_{Q/2}\zeta[\mathcal A^k(Dw^k)-\mathcal A^k(Dw)]
\cdot(Dw^k-Dw)\,\mathrm{d}y\to0.
\end{aligned}
$$

For a fixed constant $C_0>0$, if $\|Dw^k\|_{L^\infty(Q/2)}\le C_0$ and $\|Dw\|_{L^\infty(Q/2)}\le C_0$, since the function $z\mapsto|z|^{p-2}$ is uniformly continuous,  we can obtain
$$|A^k(w_1^k)-A(w_1)|\to 0 \quad \text{ and }\quad |B^k(w_2^k)-B(w_2)|\to 0.$$
Moreover, uniform convergence of $\mathcal{A}^k$ gives
\begin{align}\label{ak-a Lfz to 0}
\|\mathcal A^k(w_1^k,w_2^k)-\mathcal A(w_1,w_2)\|_{L^2(\operatorname{supp}\zeta)}\to0.
\end{align}
On the one hand, by \eqref{strong conver and weak L2 conver} and \eqref{ak-a Lfz to 0}, we get
\begin{align}\label{akdw}
\int_{Q/2}\zeta\mathcal A^k(Dw)\cdot(Dw^k-Dw)\,\mathrm{d}y
&=\int_{Q/2}\zeta[\mathcal A^k(Dw)-\mathcal A(Dw)]\cdot(Dw^k-Dw)\,\mathrm{d}y\notag\\
&\quad+\int_{Q/2}\zeta\mathcal A(Dw)\cdot(Dw^k-Dw)\,\mathrm{d}y\to0.
\end{align}
On the other hand,
 taking test function $\varphi=\zeta(w^k-w)$ in \eqref{eq:AKBK WK}, which is admissible by choosing a nonnegative function $\zeta\in C_c^\infty(Q/2)$, we obtain
\begin{align*}
\int_{Q/2}\zeta\mathcal A^k(Dw^k)\cdot(Dw^k-Dw)\,\mathrm{d}y
=-\int_{Q/2}(w^k-w)\mathcal A^k(Dw^k)\cdot D\zeta\,\mathrm{d}y.
\end{align*}
Since $\mathcal{A}^k(Dw^k)$ is uniformly bounded on $\operatorname{supp}\zeta$, we have
\begin{align*}
\left|\int_{Q/2}(w^k-w)\mathcal A^k(Dw^k)\cdot D\zeta\,\mathrm{d}y\right|
\le C\|w^k-w\|_{L^\infty(\operatorname{supp}\zeta)}
\int_{Q/2}|D\zeta|\,\mathrm{d}y\to0,
\end{align*}
where $C=C(p,C_0)$ is independent of $k$.
This infers that 
\begin{align}\label{zeta AkDwk Dwk-Dw}
  \int_{Q/2}\zeta\mathcal A^k(Dw^k)\cdot(Dw^k-Dw)\,\mathrm{d}y\to 0  
\end{align}

Combining \eqref{zeta AkDwk Dwk-Dw} and \eqref{akdw}, we conclude that
\begin{align}\label{limit A}
\int_{Q/2}\zeta[\mathcal A^k(Dw^k)-\mathcal A^k(Dw)]\cdot(Dw^k-Dw)\,\mathrm{d}y\to0.
\end{align}
The conclusion \eqref{eq:strong-gradient-convergence} follows as desired.
\end{proof}

\subsection{Local $C^1$ regularity of the limit equation}
According to Lemma~\ref{lem:strong-convergence},
we can identify the limit equation.  By \eqref{eq:strong-gradient-convergence}
and \eqref{ak-a Lfz to 0}, we obtain
$$
A^k(w^k_1)\to A(w_1)\ \text{in }L^{p/(p-1)}_{\mathrm{loc}}(Q/2),
\qquad B^k(w^k_2)\to(p-1)|b|^{p-2}w_2\
\text{in }L^2_{\mathrm{loc}}(Q/2).
$$
Passing to the limit against , we derive the limit equation  
\begin{align}\label{limit equation}
\partial_{y_1}\left((p-1)\int_0^{w_{y_1}}
\left|c+dt\right|^{p-2}\,\mathrm{d}t\right) +(p-1)|b|^{p-2}w_{y_2y_2}=0.
\end{align}
We shall show that the limit function $w$ belongs to $C^1_{\mathrm{loc}}(Q/2)$.
\begin{prop}
    The weak solution $w$ to the limit equation \eqref{limit equation} is a $C^1_{loc}(Q/2)$ function.
\end{prop}
\begin{proof}
\textbf{Case 1:}
For $d=0$ case, then $\left|c\right|=1$, and \eqref{limit equation} can be rewritten as
$$
w_{y_1y_1}+|b|^{p-2}w_{y_2y_2}=0.
$$
It is easy to get 
$w\in C^\infty_{\mathrm{loc}}(Q/2)$.

\textbf{Case 2:}
Assume that $d>0$, and set
$$
\begin{aligned}
V(y)=w(y)+\frac{c}{d}\,y_1.
\end{aligned}
$$
Observe that the function $V$ is the weak solution to the following equation
$$
d^{p-2}\partial_{y_1}g_p(V_{y_1})
+(p-1)|b|^{p-2}V_{y_2y_2}=0,
$$
with the corresponding weak formula
\begin{align}\label{weak V}
    \int_{Q/2} d^{p-2}g_p(V_{y_1})\varphi_{y_1}+(p-1)|b|^{p-2}V_{y_2}\varphi_{y_2}\,\mathrm{d}y=0 \quad \text{ for }\varphi \in C_c^\infty(Q/2).
\end{align}
Note $\kappa=\left(\frac{d^{p-2}}{(p-1)|b|^{p-2}}\right)^{1/2}$.
Let $y=(z_1,z_2/\kappa)$ and $W(z_1,z_2)=V(z_1,z_2/\kappa)$, 
for $\psi\in C_c^\infty((-1/2,1/2)\times(-\kappa/2,\kappa/2))$,
inverting $\varphi(y)=\psi(y_1,\kappa y_2)$ in \eqref{weak V}, 
the weak formula becomes
$$
\int_{(-\frac{1}{2},\frac{1}{2})\times (-\frac{\kappa}{2},\frac{\kappa}{2})}\left[\frac{d^{p-2}}{\kappa}g_p(W_1)\psi_1
+(p-1)|b|^{p-2}\kappa W_2\psi_2\right]\,\mathrm{d}z=0.
$$
 By the definition of $\kappa$, we have $\frac{d^{p-2}}{\kappa}=(p-1)|b|^{p-2}\kappa$, thus $W$ is the weak solution to the following  equation 
$$
\partial_{z_1}g_p(W_1)+\partial_{z_2}W_2=0.
$$
Apply \cite[Theorem~1.2]{lr2018} after interchanging the coordinates,
with exponents $(2,p)$. We obtain $W\in C^1_{\mathrm{loc}}$.
Returning to the weak solution $w$, we conclude 
\begin{align}\label{wC1loc}
w\in C^1_{\mathrm{loc}}(Q/2).
\end{align}
\end{proof}
\section{Improvement of Flatness and Iteration}
The argument in this section is inspired by the work of Evans and Savin~\cite{es2008}.

Throughout this section, fix $p>2$.
All constants in this section may depend on $p$.
Assume $u(0)=0$. For $0<\lambda\le\overline{\lambda}<1$, recall the definition of $w$,
\begin{align}\label{repeat w}
    w(y_1,y_2)=\frac{u(hy_1,y_2)-ahy_1-by_2}{\lambda},
\end{align}
where $h=\max\{|a|^{(p-2)/2},\lambda^{(p-2)/p}\}$.
\begin{lem}\label{1/4tau}
    Fix $K>1$. For some $\lambda_*=\lambda_*(p,K)>0$ and $0<\tau_*=\tau_*(p,K)\le 1/(4K)$, if $\lambda\le \lambda_*$, then there exist $0<\tau_*\le\tau\le 1/(4K)$ and the vector $\mathbf{\xi}\in \rr^2$ satisfying $|\mathbf{\xi}|\le C_0$ such that 
    \begin{align}\label{lem:1/4tau}
        \max\left\{|w(y_1,y_2)-\mathbf{\xi}\cdot y|:|y_1|\le K\tau,|y_2|\le \tau \right\}\le \frac{1}{4}\tau.
    \end{align}
\end{lem}
\begin{proof}
Suppose the assertion fails. For each sufficiently large integer $k$,
choose a normalized function $w^k$ with $ 0<\lambda_k\le\min\{\overline{\lambda},1/k\}$ and $ w^k(0)=0$,
such that for every $\mathbf{e}\in\mathbb{R}^2$ with $|\mathbf{e}|\le C_0$ and every
$\tau\in[1/k,1/(4K)]$,
$$
  \max\left\{|w^k(y_1,y_2)-\mathbf{e}\cdot y|:|y_1|\le K\tau,|y_2|\le \tau \right\}> \frac{1}{4}\tau.
$$
By Lemma~\ref{lem:strong-convergence} and \eqref{wC1loc}, along a subsequence,
$w^k\to w$ locally uniformly in $\frac12 Q$, where
$w\in C^1(\frac12 Q)$, $w(0)=0$, and $|Dw(0)|\le C_0$.

Set $\xi=Dw(0)$. Since $w$ is differentiable at the origin and $K$ is
fixed, we can choose $0<\tau<1/(4K)$ such that
$$
   \max\left\{|w(y_1,y_2)-\mathbf{\xi}\cdot y|:|y_1|\le K\tau,|y_2|\le \tau \right\}< \tau/8.
$$
The rectangle $[-K\tau,K\tau]\times[-\tau,\tau]$ is compactly contained
in $\frac12 Q$. Hence, for all sufficiently large $k$, we have
$1/k\le\tau$ and
$$
    \|w^k-w\|_{L^\infty([-K\tau,K\tau]\times[-\tau,\tau])}
    <\frac{\tau}{8}.
$$
It follows that
$$
    \max_{\substack{|y_1|\le K\tau\\ |y_2|\le\tau}}
    |w^k(y_1,y_2)-\xi\cdot y|
    \le
    \|w^k-w\|_{L^\infty([-K\tau,K\tau]\times[-\tau,\tau])}
    +\max_{\substack{|y_1|\le K\tau\\ |y_2|\le\tau}}
    |w(y_1,y_2)-\xi\cdot y|
    <\frac{\tau}{4}.
$$
This contradicts the choice of $w^k$.
\end{proof}
Fix $K=2\max\{1,(1+C_0)^{(p-2)/2}\}$, which depends only on $p$. Choose $\lambda_*,\tau_*$ by Lemma \ref{1/4tau}. In addition, choose $\lambda_*\le\overline{\lambda}$ such that 
\begin{align}\label{condition lambda*}
    \frac{C_0}{1-4^{-2/p}}\lambda_*^{2/p}\le 1/2,\quad \frac{4}{3}C_0\lambda_*\le 1/8 .
\end{align}
\begin{prop}\label{prop: beta}
    Set the unit vector
    $$\mathbf{e}_0=(a_0,b_0)\in \rr^2\text{ with }a_0^2+b_0^2=1\text{ and }|b_0|\ge 1/\sqrt{2}.$$
    For $0<\lambda_0\le \lambda_*$ and $h_0=\max\{|a_0|^{(p-2)/2},\lambda_0^{(p-2)/p}\}$,  let $u$ solve \eqref{aeq} near the rectangle $Q_{h_0}$, with $u(0)=0$. Assume
    \begin{align}\label{eq:initial-rectangle-flatness}
        \max_{Q_{h_0}}|u-a_0x_1-b_0x_2|\le  \lambda_0,
    \end{align}
    where 
    \begin{align*}
        Q_{h_0}=\Big\{(x_1,x_2):|x_1|\le h_0,|x_2|\le 1\Big\}.
    \end{align*}
    Then there exist constants $C=C(p)>0$ and $\beta=\beta(p)\in(0,1)$ such that 
    \begin{align}\label{beta}
        |Du(x)-Du(0)|\le C\lambda_0^{2/p-(p-2)\beta/p}|x|^\beta\quad \text{ for }
        |x|\le 1/4\lambda_0^{(p-2)/p}.
    \end{align}
\end{prop}

\begin{proof}
\textit{step1.} We construct one step of the iteration.
Set $u^0=u$, $r_0=1$, and $\lambda_k=4^{-k}\lambda_0$ for $k\ge 0$.
Suppose $u^k$ solves \eqref{aeq} in $Q_{h_k}$, $u^k(0)=0$, and
$$
    \max_{Q_{h_k}}|u^k-a_kx_1-b_kx_2|\le\lambda_k,
$$
where
$|a_k|\le 2$, $\frac12\le |b_k|\le 2$ and $ h_k=\max\{|a_k|^{(p-2)/2},\lambda_k^{(p-2)/p}\}$.
These conditions hold for $k=0$ by \eqref{eq:initial-rectangle-flatness}
and the assumptions on $\mathbf{e}_0$. Recall
$$
    w^k(y_1,y_2)
    =\frac{u^k(h_ky_1,y_2)-a_kh_ky_1-b_ky_2}{\lambda_k}.
$$
Since $\lambda_k\le\lambda_*$ and $w^k(0)=0$, we may apply
Lemma~\ref{1/4tau}. Choose $\tau_k\in[\tau_*,1/(4K)]$ and
$\xi_k\in\mathbb{R}^2$, $|\xi_k|\le C_0$, so that \eqref{lem:1/4tau}
holds, that is,
\begin{align}\label{k 1/4tauk}
    \max_{\substack{|y_1|\le K\tau_k\\ |y_2|\le\tau_k}}
    |w^k(y)-\xi_k\cdot y|\le\frac{\tau_k}{4}.
\end{align}
We define the rescaled function and the scale for the next step by
$$
    u^{k+1}(x)=\frac{u^k(\tau_k x)}{\tau_k},
    \qquad r_{k+1}=r_k\tau_k.
$$
The inclusion $\tau_k Q_{Kh_k}\subset\frac14 Q_{h_k}$ follows from
$\tau_k\le 1/(4K)$. Thus $u^{k+1}$ is defined on $Q_{Kh_k}$.
The derivatives satisfy
$$
Du^{k+1}(x)=Du^k(\tau_kx),\qquad
D^2u^{k+1}(x)=\tau_kD^2u^k(\tau_kx)
$$
in distributions. For $\psi\in C_c^\infty(Q_{Kh_k})$, use
$\varphi(z)=\psi(z/\tau_k)$ in the equation for $u^k$. Then
$$
0=\tau_k\sum_i\int_{Q_{Kh_k}}
g_p(u^{k+1}_{x_i})\psi_{x_i}\,\mathrm{d}x.
$$
Thus $u^{k+1}$ solves \eqref{aeq} there.
Moreover, $u^{k+1}(0)=0$.

Define the new slopes by
\begin{align}
    a_{k+1}=a_k+\frac{\lambda_k}{h_k}(\xi_k)_1,
    \qquad b_{k+1}=b_k+\lambda_k(\xi_k)_2.
    \label{a_k,b_k}
\end{align}
For $x\in Q_{Kh_k}$, let $y=(\tau_k x_1/h_k,\tau_k x_2)$, then $|y_1|\le K\tau_k$ and $|y_2|\le\tau_k$. By the definitions
of $u^{k+1}$, $a_{k+1}$, and $b_{k+1}$, we have
$$
    u^{k+1}(x)-a_{k+1}x_1-b_{k+1}x_2
    =\frac{\lambda_k}{\tau_k}\bigl(w^k(y)-\xi_k\cdot y\bigr).
$$
Using \eqref{k 1/4tauk} on this rectangle, we get
$$
    \max_{x\in Q_{Kh_k}}
    \bigl|u^{k+1}(x)-a_{k+1}x_1-b_{k+1}x_2\bigr|
    \le \frac{\lambda_k}{\tau_k}\frac{\tau_k}{4}
    =\lambda_{k+1}.
$$
Since $|a_k|\le h_k^{2/(p-2)}$ and
$\lambda_k\le h_k^{p/(p-2)}$, we have
$$
|a_{k+1}|\le |a_k|+C_0\lambda_k/h_k
\le(1+C_0)h_k^{2/(p-2)}.
$$
Also $\lambda_{k+1}^{(p-2)/p}=4^{-(p-2)/p}\lambda_k^{(p-2)/p}\le h_k$.
Therefore
\begin{align}\label{eq:rectangle-width}
h_{k+1}
&=\max\{|a_{k+1}|^{(p-2)/2},\lambda_{k+1}^{(p-2)/p}\}\notag\\
&\le\max\{(1+C_0)^{(p-2)/2},1\}h_k\le Kh_k.
\end{align}
By \eqref{eq:rectangle-width}, $Q_{h_{k+1}}\subset Q_{Kh_k}$, and the flatness estimate holds
on $Q_{h_{k+1}}$.

\noindent\textit{step2.} We check that the slopes stay in the required range.
By \eqref{a_k,b_k} and $h_k\ge\lambda_k^{(p-2)/p}$,
\begin{align}
    |a_{k+1}-a_k|&\le C_0\lambda_k/h_k\le C_0\lambda_k^{2/p},
    \qquad |b_{k+1}-b_k|\le C_0\lambda_k.
    \label{ak+1-ak,bk+1-bk}
\end{align}
Summing \eqref{ak+1-ak,bk+1-bk} through index $k$ and using
\eqref{condition lambda*} gives
$$
    \begin{aligned}
    |a_{k+1}-a_0|
    &\le C_0\lambda_0^{2/p}\sum_{j=0}^k4^{-2j/p}
    \le \frac{C_0}{1-4^{-2/p}}\lambda_0^{2/p}\le\frac12,\\
    |b_{k+1}-b_0|
    &\le C_0\lambda_0\sum_{j=0}^k4^{-j}
    \le\frac43 C_0\lambda_0\le\frac18.
    \end{aligned}
$$
Since $|a_0|\le 1$ and $1/\sqrt{2}\le |b_0|\le 1$, we have
$|a_{k+1}|\le 2$ and $1/2<|b_{k+1}|<2$. The iteration therefore
continues for every $k\ge0$.

\noindent\textit{step3.} We estimate the gradient at each scale.
For $k\ge1$, the definitions give
$$
    r_k=\tau_{k-1}\cdots\tau_0,\qquad
    u^k(x)=\frac{u(r_k x)}{r_k},\qquad Du^k(x)=Du(r_k x).
$$
The last two identities also hold for $k=0$. Proposition~\ref{prop}
applied to $w^k$ gives
$$
    |Du(y)-(a_k,b_k)|
    \le C\left(\frac{\lambda_k}{h_k}+\lambda_k\right)
    \le C\lambda_k^{2/p}
    \qquad\text{for }y\in\frac12 r_k Q_{h_k}.
$$
Taking $y=0$ gives $|Du(0)-(a_k,b_k)|\le C\lambda_k^{2/p}$.
Since $B_{r_k\min\{h_k,1\}/4}\subset\frac12 r_kQ_{h_k}$,
the triangle inequality yields
\begin{align}
    |Du(y)-Du(0)|\le C\lambda_k^{2/p}
    \qquad\text{for }y\in B_{r_k\min\{h_k,1\}/4}.
    \label{Du(y)-Du(0) in ball}
\end{align}

\noindent\textit{step4.} We pass from the discrete estimates to \eqref{beta}.
Since $r_k\ge\tau_*^k$ and $\min\{h_k,1\}\ge\lambda_k^{(p-2)/p}$,
$$
\frac{r_k\min\{h_k,1\}}4
\ge\frac14\lambda_0^{(p-2)/p}(\tau_*4^{-(p-2)/p})^k=:R_k.
$$
Set
$$
\beta=\frac{(2/p)\log4}{\log(4^{(p-2)/p}/\tau_*)}\in(0,1).
$$
Then $2/p-(p-2)\beta/p=\frac{(2/p)\log(1/\tau_*)}{\log(4^{(p-2)/p}/\tau_*)}>0$ and
$(\tau_*4^{-(p-2)/p})^\beta=4^{-2/p}$.
For $0<|y|<R_0$, choose $k\ge0$ such that $R_{k+1}\le|y|<R_k$.
Then $R_k\le(4^{(p-2)/p}/\tau_*)|y|$.
Using \eqref{Du(y)-Du(0) in ball}, we obtain
$$
\begin{aligned}
|Du(y)-Du(0)|
&\le C\lambda_0^{2/p}4^{-2k/p}
=C\lambda_0^{2/p}(R_k/R_0)^\beta\\
&\le C\lambda_0^{2/p}(|y|/R_0)^\beta
\le C\lambda_0^{2/p-(p-2)\beta/p}|y|^\beta,\qquad C=C(p).
\end{aligned}
$$
The estimate at zero is immediate, and continuity gives it at $|y|=R_0$.
This proves \eqref{beta}.
\end{proof}
For the next estimate, set
\begin{align}\label{M}
    M=\|u\|_{L^\infty(B_1)}.
\end{align}
\begin{prop}\label{prop: alpha}
  Let $p>2$ and let $u$ solve \eqref{aeq} in $B_1$. Assume $u(0)=0$ . Then there exists a constant $\alpha=\alpha(p)\in(0,1)$ and $C=C(p)$ such that, for any $x\in B_{1/2}$,
  \begin{align}\label{alpha}
      |Du(x)-Du(0)|\le C\|u\|_{L^\infty(B_1)}|x|^\alpha.
  \end{align}
\end{prop}
\begin{proof}
Let $M$ be as in \eqref{M}. We may assume $M>0$.

\noindent\textit{step1.} We fix the scale for the iteration. 
Apply \eqref{omega 1} to $u/M$. The resulting function $\omega_{p,1}$ is
nonnegative and non-decreasing, with $\omega_{p,1}(t)\to0$ as $t\downarrow0$.
For $0<\theta<1/8$ and $x\in B_2$, then $t\theta x\in B_{1/2}$
for every $t\in[0,1]$. Since $u(0)=0$, we can deduce that
$$
    \begin{aligned}
    \left|\frac{u(\theta x)}{\theta}-Du(0)\cdot x\right|
    &=\left|\int_0^1[Du(t\theta x)-Du(0)]\cdot x\,\mathrm{d}t\right|\\
    &\le M|x|\omega_{p,1}(\theta|x|)\le 2M\omega_{p,1}(2\theta).
    \end{aligned}
$$
Choose $0<\delta<\min\{1/8,\lambda_*/8\}$ and set
$\mu=1/8+\delta<1/4$. Fix $0<\theta<\min\{1/8,\mu\}$ so that
$2\omega_{p,1}(2\theta)\le\delta$. Then
\begin{align}
    \sup_{B_2}\left|\frac{u(\theta x)}{\theta}-Du(0)\cdot x\right|
    \le\delta\|u\|_{L^\infty(B_1)}.
    \label{uLinfty B1}
\end{align}

For $k\ge0$, set
$$
    \mathbf{e}=Du(0),\qquad
    v^k(x)=\frac{u(\theta^k x)}{\theta^k},\qquad
    M_k=\|v^k\|_{L^\infty(B_1)}.
$$
We have
$$
Dv^k(x)=Du(\theta^kx),\qquad D^2v^k(x)=\theta^kD^2u(\theta^kx).
$$
For $\psi\in C_c^\infty(B_1)$, the test function
$\varphi(z)=\psi(z/\theta^k)$ gives
$$
0=\theta^k\sum_i\int_{B_1}g_p(v^k_{x_i})\psi_{x_i}\,\mathrm{d}x.
$$
Thus $v^k$ solves \eqref{aeq} in $B_1$.
In particular, $v^k(0)=0$, $Dv^k(0)=\mathbf{e}$, and $M_0=M$.
Let $L\ge1$ be the constant in the interior gradient bound in Section~2.1.
Then
$$
    |\mathbf{e}|=|Dv^k(0)|\le \|Dv^k\|_{L^\infty(B_{1/2})}\le L M_k.
$$
If $M_k=0$ for some $k$, then $\mathbf{e}=0$ and $M_j=0$ for every $j\ge k$.

\noindent\textit{step2.} We first consider the case
$|\mathbf{e}|\le M_k/8$ for every $k\ge0$. Applying \eqref{uLinfty B1} to $v^k$
gives
$$
    \begin{aligned}
    M_{k+1}
    &\le
    \left\|\frac{v^k(\theta x)}{\theta}-\mathbf{e}\cdot x\right\|_{L^\infty(B_1)}
    +\|\mathbf{e}\cdot x\|_{L^\infty(B_1)}\\
    &\le\delta M_k+|\mathbf{e}|\le\left(\delta+\frac18\right)M_k
    =\mu M_k.
    \end{aligned}
$$
Thus $M_k\le\mu^k M$. Since $|e|\le\mu^k M/8$ for every $k$, we have
$\mathbf{e}=0$. Set $\alpha_0=\log\mu/\log\theta\in(0,1)$.
For $0<|y|\le 1/2$, choose $j\ge0$ so that
$\theta^{j+1}/2<|y|\le\theta^j/2$. The interior gradient bound yields
\begin{align}
    |Du(y)-Du(0)|=|Du(y)|
    &=|Dv^j(y/\theta^j)|\le L M_j\le L\mu^j M\notag\\
    &=L M\theta^{j\alpha_0}
      \le L M(2/\theta)^{\alpha_0}|y|^{\alpha_0}
      \le C M|y|^{\alpha_0}.
    \label{eq:gradient-zero-slope}
\end{align}

\noindent\textit{step3.} We now consider the first scale at which \(|\mathbf{e}|>M_j/8\). Set
$$
    k=\min\{j\ge0:\ |\mathbf{e}|>M_j/8\}.
$$
The recurrence in step2 applies for $0\le j<k$. Hence
$M_j\le\mu^j M$ for $0\le j\le k$, and
$0<M_k/8<|\mathbf{e}|\le L M_k$. Set $\lambda_0=\delta M_k/|\mathbf{e}|$. Then
$$
    \frac{\delta}{L}\le\lambda_0\le 8\delta\le\lambda_*.
$$
Applying \eqref{uLinfty B1} to $v^k$ and dividing by $|\mathbf{e}|$ gives
$$
    \sup_{B_2}\left|\frac{v^{k+1}(x)}{|\mathbf{e}|}-\frac{\mathbf{e}}{|\mathbf{e}|}\cdot x\right|
    \le\frac{\delta M_k}{|\mathbf{e}|}=\lambda_0.
$$
Write $\mathbf{e}/|\mathbf{e}|=(a_0,b_0)$. By interchanging the coordinates if necessary,
we may assume $|b_0|\ge1/\sqrt{2}$, since \eqref{aeq} is invariant under
this interchange. With $h_0=\max\{|a_0|^{(p-2)/2},\lambda_0^{(p-2)/p}\}\le1$, we have
$Q_{h_0}\subset Q\subset B_2$. Thus the normalized solution
$v^{k+1}/|\mathbf{e}|$ satisfies the hypotheses of Proposition~\ref{prop: beta}.
By \eqref{beta} and $\lambda_0^{2/p-(p-2)\beta/p}\le1$,
$$
    |Dv^{k+1}(x)-Dv^{k+1}(0)|
    \le C|\mathbf{e}||x|^\beta
    \qquad\text{for }|x|\le\frac14\lambda_0^{(p-2)/p}.
$$
Since $\lambda_0\ge\delta/L$, this bound holds for
$|x|\le\frac14(\delta/L)^{(p-2)/p}$. Using $Dv^{k+1}(x)=Du(\theta^{k+1}x)$
and $|\mathbf{e}|\le L M_k$, we obtain
\begin{align}
    |Du(y)-Du(0)|
    &=\left|Dv^{k+1}\left(\frac{y}{\theta^{k+1}}\right)-Dv^{k+1}(0)\right|
      \notag\\
    &\le C M_k\theta^{-(k+1)\beta}|y|^\beta
    \qquad\text{for }|y|\le\frac14(\delta/L)^{(p-2)/p}\,\theta^{k+1}.
    \label{Duy-Du0 Mk beta}
\end{align}

\noindent\textit{step4.} We combine the estimates with the exponent
$\alpha=\min\{\alpha_0,\beta\}\in(0,1)$. If the hypothesis of step2 holds,
\eqref{eq:gradient-zero-slope} implies \eqref{alpha}, since $Du(0)=0$
and $|y|^{\alpha_0}\le |y|^\alpha$ for $|y|\le1/2$. It remains to
consider the case of step3.

For $0<|y|\le\frac14(\delta/L)^{(p-2)/p}\,\theta^{k+1}$, we have
$|y|/\theta^{k+1}\le1$. By \eqref{Duy-Du0 Mk beta} and $M_k\le\mu^k M$,
$$
    \begin{aligned}
    |Du(y)-Du(0)|
    &\le C M\mu^k\left(\frac{|y|}{\theta^{k+1}}\right)^\beta\\
    &\le C M\theta^{k\alpha_0}
       \left(\frac{|y|}{\theta^{k+1}}\right)^\alpha\\
    &=C M\theta^{k(\alpha_0-\alpha)-\alpha}|y|^\alpha
    \le C M\theta^{-\alpha}|y|^\alpha.
    \end{aligned}
$$
For $\frac14(\delta/L)^{(p-2)/p}\,\theta^{k+1}<|y|\le\theta^k/2$, the interior
gradient bound for $v^k$ gives
$$
    \begin{aligned}
    |Du(y)-Du(0)|
    &\le |Dv^k(y/\theta^k)|+|Dv^k(0)|
     \le 2L M_k\le 2L M\theta^{k\alpha_0}\\
    &\le 2L M\theta^{k\alpha}
     \le 2L M\left(\frac14(\delta/L)^{(p-2)/p}\right)^{-\alpha}
             \theta^{-\alpha}|y|^\alpha.
    \end{aligned}
$$
Finally, if $\theta^k/2<|y|\le1/2$, choose $0\le j<k$ such that
$\theta^{j+1}/2<|y|\le\theta^j/2$. The gradient bound for $v^j$ yields
$$
    \begin{aligned}
    |Du(y)-Du(0)|
    &\le 2L M_j\le 2L M\theta^{j\alpha_0}
    \le 2L M\theta^{j\alpha}\\
    &\le 2L M(2/\theta)^\alpha|y|^\alpha.
    \end{aligned}
$$
All constants in these bounds are independent of $u$. Together with
the immediate case $y=0$, they prove \eqref{alpha}.
\end{proof}
\section{Proof of Main Theorem}
\begin{proof}[Proof of Theorem~\ref{thm: main}]
Assume first that $p>2$. We prove the estimate on the unit ball. Fix $z\in B_{1/2}$,
set $r=1/4$, and define
$$
    U_z(x)=\frac{u(z+rx)-u(z)}{r},
    \qquad x\in B_1.
$$
Since $B_r(z)\subset B_1$, the rescaled function $U_z$ solves
\eqref{aeq} in $B_1$. Moreover,
$$
    U_z(0)=0,\qquad
    \|U_z\|_{L^\infty(B_1)}
    \le r^{-1}\operatorname{osc}_{B_1}u,
    \qquad DU_z(x)=Du(z+rx).
$$
Let $y\in B_{1/2}$. If $|y-z|\le 1/8$, we apply \eqref{alpha}
to $U_z$ at $(y-z)/r$, using continuity at $|y-z|=1/8$. This gives
$$
    \begin{aligned}
    |Du(y)-Du(z)|
    &=\left|DU_z\left(\frac{y-z}{r}\right)-DU_z(0)\right|\\
    &\le C\|U_z\|_{L^\infty(B_1)}
        \left|\frac{y-z}{r}\right|^\alpha\\
    &\le Cr^{-1-\alpha}\operatorname{osc}_{B_1}u\,|y-z|^\alpha.
    \end{aligned}
$$
If $|y-z|>1/8$, the interior gradient bound applied to $u-u(z)$ gives
$$
    |Du(y)-Du(z)|
    \le 2L\operatorname{osc}_{B_1}u
    \le 2L8^\alpha\operatorname{osc}_{B_1}u\,|y-z|^\alpha.
$$
Combining the two cases, we obtain
$$
    [Du]_{C^{0,\alpha}(B_{1/2})}
    \le C\operatorname{osc}_{B_1}u.
$$
Now let $B_R(z)\Subset\Omega$ and define
$$
    U(x)=\frac{u(z+Rx)-u(z)}{R},
    \qquad x\in B_1.
$$
The derivative identities are
$$
DU(x)=Du(z+Rx),\qquad D^2U(x)=R D^2u(z+Rx).
$$
For $\psi\in C_c^\infty(B_1)$, use $\varphi(y)=\psi((y-z)/R)$.
The weak equation gives
$$
0=R\sum_i\int_{B_1}g_p(U_{x_i})\psi_{x_i}\,\mathrm{d}x.
$$
Thus $U$ solves \eqref{aeq} in $B_1$. Hence
$$
    [DU]_{C^{0,\alpha}(B_{1/2})}
    =R^\alpha[Du]_{C^{0,\alpha}(B_{R/2}(z))},
    \qquad
    \operatorname{osc}_{B_1}U
    =R^{-1}\operatorname{osc}_{B_R(z)}u.
$$
Applying the unit-ball estimate to $U$ and using these identities yields
$$
    [Du]_{C^{0,\alpha}(B_{R/2}(z))}
    \le \frac{C}{R^{1+\alpha}}\operatorname{osc}_{B_R(z)}u.
$$

\end{proof}
\paragraph{Note on the development of this work.}
This problem has long been of interest to us. In September 2026,
inspired by the work of Evans and Savin~\cite{es2008}, we began
developing our approach and preparing this manuscript.
AI tools assisted in exploring some ideas and preparing the manuscript.
Most of the mathematical work was carried out by the authors,
who take full responsibility for the contents of this paper.Our approach was developed independently
and is based on intrinsic rescaling and an improvement of flatness.

We recently became aware of the preprint by Yigit Katgi~\cite{katgi2026},
submitted to arXiv on 9 December 2026, which addresses the same
regularity problem,
whereas Katgi's proof relies on a maximum principle for nonlinear
divided differences. We therefore make this manuscript available
on arXiv to present our alternative approach to the problem.

\end{document}